\documentclass[11pt,a4paper]{article}

\usepackage[margin=1in]{geometry}
\usepackage{amsmath,amssymb,amsthm}
\usepackage{enumitem}

\usepackage{tikz,graphicx}
\usetikzlibrary{arrows.meta,decorations.markings}

\usepackage{setspace}
\usepackage{float}
\usepackage{booktabs}
\usepackage[noadjust]{cite}

\usepackage[colorlinks=true,linkcolor=black,citecolor=black,urlcolor=black]{hyperref}
\hypersetup{pdftitle={Disjoint total dominating sets in graphs on surfaces},
pdfauthor={Hyemin Kwon, Boram Park, Yoshio Sano}}

\theoremstyle{plain}
\newtheorem{theorem}{Theorem}[section]
\newtheorem{lemma}[theorem]{Lemma}
\newtheorem{proposition}[theorem]{Proposition}
\newtheorem{corollary}[theorem]{Corollary}

\numberwithin{equation}{section}

\theoremstyle{definition}

\newtheorem{remark}[theorem]{Remark}

\newcommand{\Z}{\mathbb{Z}}
\newcommand{\cH}{\mathcal{H}}
\newcommand{\cG}{\mathcal{G}}

\title{Disjoint total dominating sets in graphs on surfaces}

\author{Hyemin Kwon
\thanks{Department of Mathematics Education,
Seoul National University, Seoul, Republic of Korea.
E-mail: \texttt{khmin1121@snu.ac.kr}}
\and
Boram Park
\thanks{Department of Mathematics Education,
Seoul National University, Seoul, Republic of Korea.
E-mail: \texttt{borampark@snu.ac.kr}}
\and
Yoshio Sano
\thanks{Department of Computer Science,
Institute of Systems and Information Engineering,
University of Tsukuba, Tsukuba, Ibaraki, Japan.
E-mail: \texttt{sano@cs.tsukuba.ac.jp}}}

\date{}

\begin{document}

\maketitle

\begin{abstract}
A $2$-total domatic coloring of a graph is a coloring of its vertices with two colors such that every vertex has a neighbor of each color.
For a surface $\Sigma$, let $d(\Sigma)$ be the least integer $d$ such that every graph of minimum degree at least $d$ that can be embedded in $\Sigma$ has a $2$-total domatic coloring.
Rotenberg, Rutschmann, and Thomassen proved that every planar graph of minimum degree at least $3$ has a $2$-total domatic coloring, which, together with cycles of length not divisible by $4$, gives $d(\Sigma)=3$ when $\Sigma$ is the sphere.
We prove that $d(\Sigma)=4$ for every surface $\Sigma$ of Euler genus $1$, $2$, or $3$.
We also prove that $d(\Sigma)=\log_2 g-\Theta(\log\log g)$ as the Euler genus $g$ of $\Sigma$ goes to infinity, and determine the limit inferior and the limit superior of $(\log_2 g-d(\Sigma))/\log_2\log_2 g$ in terms of the minimum number of hyperedges of a $k$-uniform hypergraph that is not $2$-colorable.
\end{abstract}



\section{Introduction}\label{sec:intro}

Unless otherwise specified, all graphs in this paper are finite and simple.
A set $D\subseteq V(G)$ is a \emph{total dominating set} of a graph $G$ if every vertex of $G$ has a neighbor in $D$.
The \emph{total domatic number} of $G$ is the maximum number of pairwise disjoint total dominating sets of $G$.
A \emph{$2$-total domatic coloring} (\emph{$2$-TDC}) is a map $c\colon V(G)\to\{1,2\}$ such that every vertex has a neighbor of each color.
Thus $G$ has a $2$-TDC if and only if its total domatic number is at least $2$.
Such colorings are also called $2$-coupon colorings~\cite{CKTV15}.

There are graphs of arbitrarily large minimum degree with no $2$-TDC~\cite{Zel89}.
For planar graphs, Goddard and Henning~\cite{GH18} conjectured that every triangulation with at least four vertices has a $2$-TDC.
Nagy~\cite{Nag18} proved the conjecture for Hamiltonian triangulations.
Francis, Illickan, Jose, and Rajendraprasad~\cite{FIJR24} proved that every near-triangulation of minimum degree at least $3$ has a $2$-TDC, where a \emph{near-triangulation} is a simple plane graph whose faces other than the outer face are bounded by three edges.
Rotenberg, Rutschmann, and Thomassen~\cite{RRT26} proved that every planar graph of minimum degree at least $3$ has a $2$-TDC.

A \emph{surface} is a compact connected $2$-manifold without boundary.
The \emph{Euler genus} of a surface $\Sigma$ is $g(\Sigma)=2-\chi(\Sigma)$, where $\chi(\Sigma)$ is the Euler characteristic of $\Sigma$.
For each integer $h\ge0$, we write $\mathbb{S}_h$ for the orientable surface with $h$ handles, and for each integer $h\ge1$, we write $\mathbb{N}_h$ for the nonorientable surface with $h$ crosscaps.
Let $d(\Sigma)$ be the least integer $d$ such that every graph of minimum degree at least $d$ embeddable in $\Sigma$ has a $2$-TDC.
Such an integer exists.
Indeed, Euler's formula gives $|E(G)|\le3|V(G)|+3g(\Sigma)-6$ for every graph $G$ with at least three vertices that can be embedded in $\Sigma$, and hence every graph that can be embedded in $\Sigma$ has minimum degree at most $2g(\Sigma)+6$.
The planar result gives $d(\mathbb S_0)=3$, since a cycle has a $2$-TDC if and only if its length is divisible by $4$.
We determine $d(\Sigma)$ for surfaces of Euler genus at most $3$ and study its growth with the Euler genus.

Following~\cite{RRT26}, for a bipartite graph $G$ with bipartition $(S,T)$, a \emph{half-$2$-TDC on $T$} is a map $c\colon T\to\{1,2\}$ such that every vertex of $S$ has a neighbor of each color.
Our first result extends the planar half-$2$-TDC theorem of Rotenberg, Rutschmann, and Thomassen~\cite{RRT26}.

\begin{theorem}\label{thm:half}
Let $\Sigma$ be a surface of Euler genus at most $3$, and let $G$ be a bipartite graph embeddable in $\Sigma$ with bipartition $(S,T)$ such that every vertex of $S$ has degree at least $4$.
Then $G$ has a half-$2$-TDC on $T$.
\end{theorem}

For the sphere, $3$ suffices in place of $4$~\cite{RRT26}.
Besides the sphere, the surfaces of Euler genus at most $3$ are the projective plane $\mathbb{N}_1$, the torus $\mathbb{S}_1$, the Klein bottle $\mathbb{N}_2$, and the nonorientable surface $\mathbb N_3$. The degree condition in Theorem~\ref{thm:half} is best possible for each of these four surfaces (see Proposition~\ref{prop:lower}\ref{it:gen3-half}).

The passage from half-$2$-TDCs to $2$-TDCs does not depend on the surface.
We establish a general result for classes of graphs closed under taking subgraphs (see Theorem~\ref{thm:transfer}).
Together with Theorem~\ref{thm:half} and the examples in Subsection~\ref{sec:examples}, this gives the following.

\begin{theorem}\label{thm:main}
Let $\Sigma$ be a surface of Euler genus at most $3$. Then $d(\Sigma)\le 4$.
Moreover, $d(\mathbb{N}_1)=d(\mathbb{S}_1)=d(\mathbb{N}_2)=d(\mathbb{N}_3)=4$.
\end{theorem}

For each integer $k\ge2$, let $m_2(k)$ be the minimum number of hyperedges of a $k$-uniform hypergraph that is not $2$-colorable.
Let
\[
\theta_-=\liminf_{k\to\infty}
\frac{\log_2\bigl(m_2(k)/2^k\bigr)}{\log_2 k}
\qquad\text{and}\qquad
\theta_+=\limsup_{k\to\infty}
\frac{\log_2\bigl(m_2(k)/2^k\bigr)}{\log_2 k}.
\]
Our next result relates the asymptotic behavior of $d(\Sigma)$ to that of $m_2(k)$.

\begin{theorem}\label{thm:asym}
As the Euler genus $g$ of a surface $\Sigma$ tends to infinity,
\[
\liminf_{g\to\infty}\frac{\log_2 g-d(\Sigma)}{\log_2\log_2 g}=1+\theta_-
\qquad\text{and}\qquad
\limsup_{g\to\infty}\frac{\log_2 g-d(\Sigma)}{\log_2\log_2 g}=1+\theta_+ .
\]
In particular, $d(\Sigma)=\log_2 g-\Theta(\log\log g)$, and all limit points of $(\log_2 g-d(\Sigma))/\log_2\log_2 g$ lie in $[\tfrac32,3]$.
\end{theorem}

The paper is organized as follows.
Section~\ref{sec:prelim} gives the preliminaries.
Sections~\ref{sec:half}--\ref{sec:asym} prove Theorems~\ref{thm:half}--\ref{thm:asym}. Euler's formula, Thomassen's results on hypergraphs~\cite{Tho92}, and a recoloring argument on an auxiliary graph give Theorem~\ref{thm:half}.
For arbitrary genus, counting arguments and constructions from hypergraphs give Theorem~\ref{thm:asym}.
Section~\ref{sec:concl} contains further remarks. In Subsection~\ref{subsec:total-domatic}, we prove that $d(\Sigma)\le5$ for every surface of Euler genus at most $18$, with equality for both surfaces of Euler genus $18$. 
We also consider sufficient conditions for weak colorings of embedded graphs in Subsection~\ref{subsec:weak}.

\section{Preliminaries}\label{sec:prelim}

\subsection{Embedded graphs}\label{sec:embedded}

Every surface is homeomorphic to exactly one of the surfaces $\mathbb{S}_h$ with $h\ge0$ and $\mathbb{N}_h$ with $h\ge1$.
The Euler genera of $\mathbb{S}_h$ and $\mathbb{N}_h$ are $2h$ and $h$, respectively. 
If a graph embeds in a surface $\Sigma$, then it embeds in every surface obtained from $\Sigma$ by adding handles or crosscaps.

All embeddings are assumed to be tame.
The \emph{faces} of an embedded graph are the components of the complement of its drawing, and the embedding is \emph{cellular} if every face is an open disk.
At each vertex, consecutive edges in the cyclic order of incident edges form a \emph{corner}.
Thus a vertex of degree $2$ has two corners bounded by the same pair of edges.
In a cellular embedding, the boundary of a face is traced by a \emph{facial walk}, whose length is the length of the face.
The facial walks use each corner once and together traverse every edge twice.
An immediate reversal along $vw$ is possible only if $\deg_G(w)=1$.
A cellular embedding is a \emph{triangulation} or a \emph{quadrangulation} if every facial walk has length $3$ or $4$, respectively.
We refer to~\cite{MT01} for these notions.

\begin{lemma}[{\cite[Chapter~3]{MT01}}]\label{lem:euler}
Let $G$ be a connected graph.
\begin{enumerate}[label=(\roman*),nosep]
\item\label{it:euler-inequality}
Suppose that $G$ has at least one edge and is embedded in a surface $\Sigma$ with face set $F$.
Then $|V(G)|-|E(G)|+|F|\ge\chi(\Sigma)$, with equality if and only if the embedding is cellular.
\item\label{it:min-genus-cellular}
Every embedding of $G$ in a surface of minimum Euler genus for $G$ is cellular.
\item\label{it:orientable-cellular}
If $G$ has at least one edge, then $G$ has a cellular embedding in some orientable surface.
\end{enumerate}
\end{lemma}

The equality in Lemma~\ref{lem:euler}\ref{it:euler-inequality} is Euler's formula for cellular embeddings.

For a cellularly embedded graph $G$, possibly with multiple edges, the \emph{vertex--face incidence graph} has vertex set $V(G)\cup F(G)$ and joins each face to its incident vertices.
It embeds in the same surface by choosing a point inside each face and joining it to one occurrence of each incident vertex by arcs disjoint except at that point.

\subsection{Hypergraphs}\label{sec:hypergraphs}

We allow multiple hyperedges in a hypergraph.
When we write $\cH=(V,E)$ for a hypergraph, $V$ is a finite set
and $E$ is a finite multiset of nonempty subsets of $V$.
A coloring is \emph{proper} if no hyperedge is monochromatic.
For a positive integer $t$, a hypergraph is \emph{$t$-colorable} if it has a proper $t$-coloring.
It is \emph{$k$-uniform} if every hyperedge has $k$ vertices, and \emph{critical} if it is not $2$-colorable but deleting any hyperedge makes it $2$-colorable.
A critical hypergraph has no repeated hyperedges.
The degree of a vertex is the number of hyperedges containing it.

The \emph{incidence graph} of $\cH=(V,E)$ is the bipartite graph on $V\cup E$ joining $v\in V$ to $e\in E$ when $v\in e$.
Repeated hyperedges give distinct vertices of this graph.
We call $\cH$ \emph{connected} or \emph{embeddable} in a surface if its incidence graph is.
These embeddings are preserved under taking subhypergraphs.
Every non-$2$-colorable hypergraph has a critical subhypergraph without isolated vertices, obtained by choosing an edge-minimal non-$2$-colorable subfamily and deleting isolated vertices.
The \emph{face hypergraph} of a cellularly embedded graph has one hyperedge consisting of the vertices incident to each face.
Its incidence graph is the vertex--face incidence graph.

Let $G$ be a bipartite graph with bipartition $(S,T)$ such that every vertex of $S$ has positive degree.
The hypergraph on $T$ with one hyperedge $N_G(s)$ for each $s\in S$ has incidence graph $G$.
Its proper $2$-colorings are exactly the half-$2$-TDCs on $T$. 
Thus the following holds.

\begin{lemma}\label{lem:incid}
If a hypergraph $\cH=(V,E)$ is not $2$-colorable, then its incidence graph has no half-$2$-TDC on $V$ and no $2$-TDC.
\end{lemma}

The following two results are due to Seymour~\cite{Sey74} (see also~\cite{AL86}).
We include Seymour's proof of the first as we extend
the argument to $t$ colors in Proposition~\ref{prop:weak-alon}.

\begin{lemma}[{\cite[Proposition~2]{Sey74}}]\label{lem:seymour}
Let $\cH=(V,E)$ be a critical hypergraph without isolated vertices.
Then $|E|\ge|V|$, and $\cH$ is connected.
\end{lemma}

\begin{proof}
Suppose $|E|<|V|$.
Then the system $\sum_{v\in e}x_v=0$ ($e\in E$) has a nonzero real solution $x\in \mathbb{R}^V$.
Let $V^+=\{v:x_v>0\}$ and $V^-=\{v:x_v<0\}$.
Every hyperedge that meets $V^+\cup V^-$ meets both $V^+$ and $V^-$.
Let $E'=\{e\in E:e\cap(V^+\cup V^-)=\emptyset\}$.
As $x\ne0$ and every vertex lies in a hyperedge, $E'\ne E$. 
Hence $(V,E')$ has a proper $2$-coloring by criticality.
Recoloring $V^+$ with $1$ and $V^-$ with $2$ gives a proper $2$-coloring of $\cH$, a contradiction.
If $\cH$ were disconnected, each component would have a proper $2$-coloring by criticality.
Combining these colorings would give a proper $2$-coloring of $\cH$, a contradiction. 
\end{proof}

\begin{lemma}[{\cite[Proposition~5]{Sey74}}]\label{lem:flip}
Let $\cH=(V,E)$ be a critical hypergraph, let $e\in E$ with $|e|\ge2$, and let $v\in e$.
Then there is a hyperedge $e'\in E\setminus\{e\}$ with $e\cap e'=\{v\}$.
\end{lemma}

\begin{theorem}[{\cite[Theorem~5.1]{Tho92}}]\label{thm:tho}
Let $\cH$ be a critical hypergraph without isolated vertices, with as many hyperedges as vertices, and suppose that every hyperedge has at least $2$ vertices.
Then some hyperedge of $\cH$ has at most $3$ vertices, or some vertex of $\cH$ has degree at most $3$.
\end{theorem}

By Lemma~\ref{lem:flip}, every vertex of a critical hypergraph without isolated vertices and singleton hyperedges lies in at least $2$ hyperedges.
For a hypergraph $\cH$ with a cellular embedding of its incidence graph $I$, we say that two hyperedges $x,x'$ of $\cH$ containing a vertex $u$ \emph{form a corner at $u$} if the edges $ux$ and $ux'$ of $I$ do.

\begin{lemma}\label{lem:local}
Let $\cH$ be a hypergraph in which every vertex lies in at least $2$ hyperedges and every hyperedge has at least $2$ vertices, and fix a cellular embedding of its incidence graph $I$.
\begin{enumerate}[label=(\roman*),nosep]
\item\label{it:corner4} 
Every facial walk of length $4$ or $6$ is a cycle.
In particular, if two hyperedges $x$ and $x'$ of $\cH$ form a corner at $u$ on a face of length $4$, then $x\cap x'\ne\{u\}$.
\item\label{it:local} 
If $\cH$ is critical, then every vertex of $\cH$ of degree at most $3$ has at least two corners on faces of length at least $6$.
In particular, if the embedding is a quadrangulation, then every vertex of $\cH$ has degree at least $4$.
\end{enumerate}
\end{lemma}

\begin{proof}
\ref{it:corner4} 
Since $I$ is simple and bipartite with minimum degree at least $2$, a facial walk cannot repeat a vertex at distance $2$.
Hence every facial walk of length $4$ or $6$ is a cycle.
A face of length $4$ containing the corner $x\,u\,x'$ therefore contains another vertex in $x\cap x'$.

\ref{it:local} 
Let $u$ be a vertex of $\cH$ of degree $2$ or $3$.
By Lemma~\ref{lem:flip}, each hyperedge containing $u$ has another such hyperedge meeting it only in $u$.
If $u$ has degree $2$, both corners at $u$ are formed by such a pair, and if it has degree $3$, at least two of its three corners are.
These corners lie on faces of length at least $6$ by~\ref{it:corner4}.
\end{proof}

\begin{lemma}\label{lem:count}
Let $\cH$ be a critical hypergraph without isolated vertices, embeddable in a surface of Euler genus $g$.
If every hyperedge of $\cH$ has size at least $4$, then
\[
\sum_{e\in E(\cH)}(|e|-4)\le2g-6.
\]
\end{lemma}

\begin{proof}
Let $I$ be the incidence graph of $\cH$, and let $m=|E(\cH)|$, $n=|V(\cH)|$, and $s=\sum_{e\in E(\cH)}(|e|-4)$.
By criticality, $I$ is connected, and Lemmas~\ref{lem:seymour} and~\ref{lem:flip} give $m\ge n$ and $\delta(I)\ge2$.
By Lemma~\ref{lem:euler}\ref{it:min-genus-cellular}, we may fix a cellular embedding of $I$ in a surface of minimum Euler genus $\gamma\le g$.
Let $4+2a_f$ be the length of each face $f$, and let $A=\sum_fa_f$.
Euler's formula gives
\begin{equation}\label{eq:surface-excess}
s+A+2(m-n)=2\gamma-4.
\end{equation}
If $m>n$, the result follows.

Suppose that $m=n$. 
By Theorem~\ref{thm:tho}, some vertex $v$ of $\cH$ has degree at most $3$.
By Lemma~\ref{lem:local}, at least two corners at $v$ lie on faces of length at least $6$, and a face of length $6$ contains $v$ at most once.
Thus $A\ge2$, giving $s\le2\gamma-6\le2g-6$.
\end{proof}

\section{Proof of Theorem~\ref{thm:half}}\label{sec:half}

We use the bound $m_2(4)\ge 23$ of \"Osterg\aa rd~\cite{Ost14} to prove Theorem~\ref{thm:half}.

\begin{proof}[Proof of Theorem~\ref{thm:half}]
Let $\Sigma$ be a surface of Euler genus at most $3$, and let $G$ be a bipartite graph embeddable in $\Sigma$ with bipartition $(S,T)$ such that every vertex of $S$ has degree at least $4$. 
Suppose that $G$ has no half-$2$-TDC on $T$. 
Then the neighborhoods of the vertices in $S$ form a non-$2$-colorable hypergraph on $T$.
Hence it has a critical subhypergraph $\cH$ without isolated vertices that is embeddable in $\Sigma$ and whose hyperedges all have at least $4$ vertices. 
Let $\cH$ have $m$ hyperedges and $n$ vertices, and let $I$ be its incidence graph.
The graph $I$ is connected by criticality, and Lemmas~\ref{lem:seymour} and~\ref{lem:flip} give $t=m-n\ge0$ and $\delta(I)\ge2$.
By Lemma~\ref{lem:count}, $\cH$ is $4$-uniform and $I$ has minimum Euler genus $3$.
Thus $\Sigma\cong\mathbb N_3$, and by Lemma~\ref{lem:euler}\ref{it:min-genus-cellular} we fix a cellular embedding of $I$ in $\Sigma$.
Let $4+2a_f$ be the length of each face $f$, and let $A=\sum_fa_f$.

Equation~\eqref{eq:surface-excess} gives
\begin{equation}\label{eq:N3}
A+2t=2,\qquad A,t\ge0.
\end{equation}
Hence $t\in\{0,1\}$.

Call a face of length greater than $4$ long.
Let $R$ consist of the vertices of $\cH$ of degree $4$ with no corner on a long face, and let $X=V(\cH)\setminus R$ and $h=|X|$.
We first bound $h$ in the two cases of~\eqref{eq:N3}.

If $t=1$, every face is a quadrilateral, so every vertex of $\cH$ has degree at least $4$ by Lemma~\ref{lem:local}\ref{it:local}.
Since $\sum_v(\deg_{\cH}(v)-4)=4m-4n=4$, we have $1\le h\le4$.

If $t=0$, the long faces consist of one face of length $8$ or two of length $6$, with at most six corners in total at vertices in $V(\mathcal H)$.
In particular, $X\ne\emptyset$.
Let $n_i$ be the number of vertices of $\cH$ of degree $i$.
By Lemma~\ref{lem:local}\ref{it:local}, the vertices of degrees $2$ and $3$ use at least $2(n_2+n_3)$ of these corners.
Thus $n_2\le3$, and at most $6-2(n_2+n_3)$ vertices of degree $4$ belong to $X$.
Since $m=n$, the total degree excess above $4$ equals the deficit $2n_2+n_3$.
Hence
\[
h\le (n_2+n_3)+\bigl(6-2(n_2+n_3)\bigr)+(2n_2+n_3)=6+n_2\le9.
\]

For $v\in R$, list its incident hyperedges in cyclic order as $e_1^v,e_2^v,e_3^v,e_4^v$.
Every corner at $v$ lies on a quadrilateral.
Hence Lemma~\ref{lem:local}\ref{it:corner4} yields 
\begin{equation}\label{eq:consec}
e_i^v\cap e_{i+1}^v\ne\{v\}\qquad(i\in\Z_4).
\end{equation}
Let $\Gamma$ have vertex set $E(\cH)$ and, for each $v\in R$, the two edges $e_1^ve_3^v$ and $e_2^ve_4^v$, labeled $v$.
By Lemma~\ref{lem:flip} and~\eqref{eq:consec}, $e_i^v\cap e_{i+2}^v=\{v\}$ for every $i\in\Z_4$.
Hence $\Gamma$ has no parallel edges.
For a walk $W$ in $\Gamma$, let $|W|$ denote its length.
For $v\in V(\cH)$, let $p_W(v)$ be the parity of the number of times $W$ traverses an edge labeled $v$.
Thus $p_W(v)=0$ for every $v\in X$.

Consider a $2$-coloring in which $e^v_1$ is the only monochromatic hyperedge, and recolor $v$.
Then $e^v_1$ is no longer monochromatic, and neither are $e^v_2$ and $e^v_4$, by~\eqref{eq:consec}.
As $\cH$ is not $2$-colorable, $e^v_3$ is now the only monochromatic hyperedge, and its color is opposite to the former color of $e^v_1$.
The same holds for every edge of $\Gamma$.
By criticality, every hyperedge $e$ is the only monochromatic hyperedge of some coloring. 
Following a closed walk $W$ based at $e$ yields a coloring in which $e$ is again the only monochromatic hyperedge.
Its final color differs from its initial color if and only if $|W|$ is odd, since each step reverses the color of the unique monochromatic hyperedge.
Comparing the initial and final colors of each $v\in e$ gives
\begin{equation}\label{eq:closedparity}
p_W(v)=|W|\pmod2\qquad(v\in e).
\end{equation}
This holds for every $e$ in the component of $W$, by applying it to $PWP^{-1}$, where $P$ is a walk from $e$ to the base of $W$ and $P^{-1}$ is its reverse.

Every component $C$ of $\Gamma$ contains a hyperedge of $\cH$ meeting $X$.
Otherwise $C$ is $4$-regular and has an Euler tour $W$ of even length.
By~\eqref{eq:closedparity}, each label occurring in $C$ occurs on both edges with that label.
Hence for every $e\in V(C)$ and $v\in e$, all four hyperedges containing $v$ belong to $C$.
As $I$ is connected, $V(C)=E(\cH)$, and then $X=\emptyset$, a contradiction.

For a closed walk $W$ in $C$, applying~\eqref{eq:closedparity} to a vertex of $X$ in a hyperedge belonging to $V(C)$ shows that $|W|$ is even.
If a label $v$ occurs on $W$, then $v$ belongs to a hyperedge in $V(C)$, and~\eqref{eq:closedparity} gives $p_W(v)=0$.
Hence $p_W(v)=0$ for every $v\in R$.
Suppose that $\Gamma$ contains three distinct internally disjoint paths $P_1,P_2,P_3$ between distinct vertices $e$ and $f$.
For every $v\in R$, applying the preceding observation to $P_iP_j^{-1}$ shows that $p_{P_1}(v)=p_{P_2}(v)=p_{P_3}(v)$. 
Since each label occurs on only two edges, these values are all $0$.
Recoloring along $P_1$ would then leave the coloring unchanged while moving its only monochromatic hyperedge from $e$ to $f$, a contradiction.
Thus any two distinct cycles of $\Gamma$ have at most one common vertex.

There is no $4$-cycle in $\Gamma$.
Indeed, each label on such a cycle must occur twice, and the two edges of each label are disjoint.
The labels therefore alternate between two vertices $a,b\in R$.
All four hyperedges on the cycle then contain both $a$ and $b$, although the endpoints of an edge labeled $a$ intersect only in $a$.

Let $c$ be the number of components of $\Gamma$.
Deleting one edge from each cycle leaves a spanning forest, so there are $2|R|-m+c=m-2(t+h)+c$ cycles.
They are edge-disjoint and each has length at least $6$, giving
\[
6\bigl(m-2(t+h)+c\bigr)\le 2|R|=2(m-t-h).
\]
Thus $4m\le10(t+h)-6c$.
For $t=0$ this gives $m\le21$, and for $t=1$ it gives $m\le11$.
Both contradict $m_2(4)\ge 23$.
\end{proof}

\section{Proof of Theorem~\ref{thm:main}}\label{sec:proofs}

\subsection{Sharpness}\label{sec:examples}

We begin with two triangulations considered by K\"undgen and Ramamurthi~\cite{KR02}.
Let $T_7$ be the graph cellularly embedded in the torus with vertex set $\Z_7$ whose faces are the fourteen triangles
\[
\Delta_i=\{i,i+1,i+3\}\quad\text{and}\quad \nabla_i=\{i,i+2,i+3\}\qquad(i\in\Z_7).
\]
This is the triangular embedding of $K_7$ in the torus~\cite{MT01}.

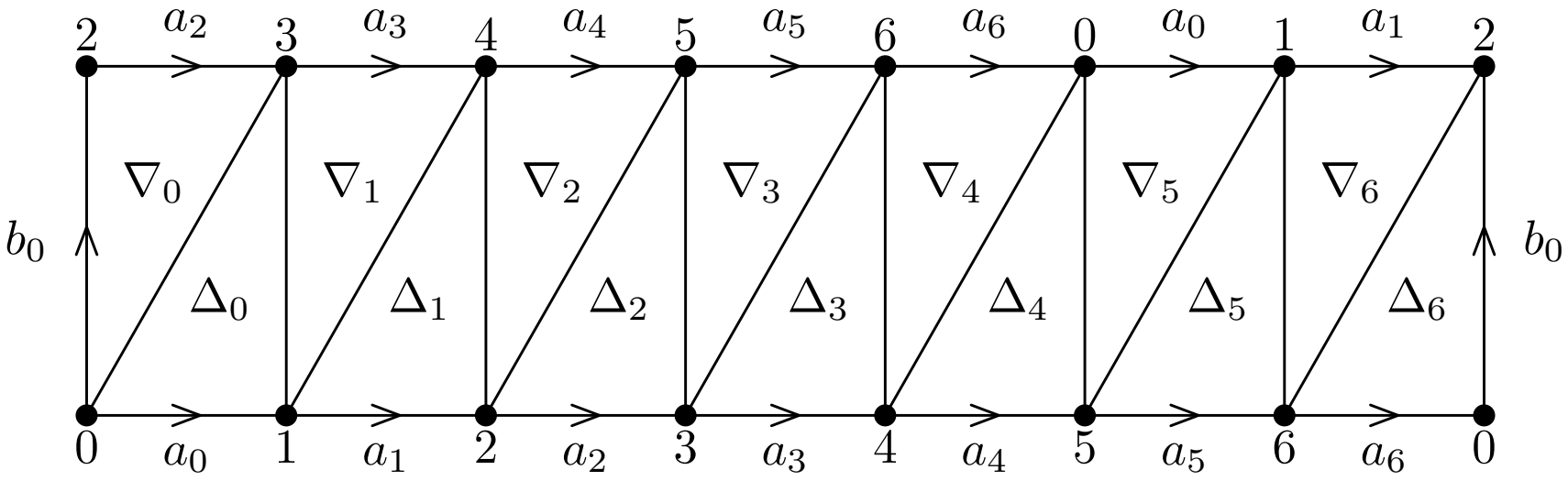
\begin{figure}[htbp]
\centering
\begin{tikzpicture}[
 scale=0.9,
 pt/.style={circle,fill,inner sep=1.6pt},
 lab/.style={font=\small},
 line width=0.55pt,
 directed/.style={
 decoration={markings,mark=at position 0.5 with {
 \draw[line cap=round,line join=round]
 (-1mm,-0.75mm) -- (1mm,0) -- (-1mm,0.75mm);
 }},
 postaction={decorate}
 }
]
 \def\step{1.6}
 \def\height{2.8}

 \foreach \i in {0,...,7} {
 \coordinate (B\i) at ({\step*\i},0);
 \coordinate (U\i) at ({\step*\i},\height);
 }

 \foreach \i in {1,...,6} {
 \draw (B\i) -- (U\i);
 }
 \draw[directed] (B0) -- (U0);
 \draw[directed] (B7) -- (U7);
 \foreach \i in {0,...,6} {
 \pgfmathtruncatemacro{\j}{\i+1}
 \pgfmathtruncatemacro{\a}{mod(\i+2,7)}
 \draw[directed] (B\i) -- (B\j);
 \draw[directed] (U\i) -- (U\j);
 \draw (B\i) -- (U\j);

 \node[lab] at ({\step*(\i+0.5)},-0.34) {$a_{\i}$};
 \node[lab] at ({\step*(\i+0.5)},{\height+0.34}) {$a_{\a}$};

 \node[lab] at ({\step*(\i+2/3)},{\height/3}) {$\Delta_{\i}$};
 \node[lab] at ({\step*(\i+1/3)},{2*\height/3}) {$\nabla_{\i}$};
 }

 \node[lab,left] at (-0.16,{\height/2}) {$b_0$};
 \node[lab,right] at ({7*\step+0.16},{\height/2}) {$b_0$};

 \foreach \i in {0,...,7} {
 \pgfmathtruncatemacro{\bottom}{mod(\i,7)}
 \pgfmathtruncatemacro{\top}{mod(\i+2,7)}
 \node[pt] at (B\i) {};
 \node[pt] at (U\i) {};
 \node[lab,below=3pt,inner sep=0pt] at (B\i) {$\bottom$};
 \node[lab,above=3pt,inner sep=0pt] at (U\i) {$\top$};
 }
\end{tikzpicture}
\caption{The cellular embedding of $T_7$ in the torus.} 
\label{fig:T7}
\end{figure}

\begin{figure}[htbp]
\centering
\begin{tikzpicture}[
 scale=0.9,
 pt/.style={circle,fill,inner sep=1.6pt},
 lab/.style={font=\small},
 line width=0.55pt,
 directed/.style={
 decoration={markings,mark=at position 0.5 with {
 \draw[line cap=round,line join=round]
 (-1mm,-0.75mm) -- (1mm,0) -- (-1mm,0.75mm);
 }},
 postaction={decorate}
 }
]
 \coordinate (H0) at (0,3);
 \coordinate (H1) at ({1.5*sqrt(3)},1.5);
 \coordinate (H2) at ({1.5*sqrt(3)},-1.5);
 \coordinate (H3) at (0,-3);
 \coordinate (H4) at ({-1.5*sqrt(3)},-1.5);
 \coordinate (H5) at ({-1.5*sqrt(3)},1.5);
 \coordinate (V4) at (-0.85,0.5);
 \coordinate (VI) at (0.85,0.5);
 \coordinate (V3) at (0,-1);

 \foreach \i in {0,...,5} {
 \pgfmathtruncatemacro{\j}{mod(\i+1,6)}
 \draw[directed] (H\i) -- (H\j);
 }

 \foreach \a/\b in {
 H0/V4,H0/VI,H1/VI,H2/VI,H2/V3,H3/V3,
 H4/V3,H4/V4,H5/V4,V4/VI,VI/V3,V3/V4%
 } {
 \draw (\a) -- (\b);
 }

 \foreach \name/\a/\b/\c in {
 A_0/H0/H1/VI,A_1/H1/H2/VI,A_2/H2/V3/VI,
 A_3/V3/V4/VI,A_4/V4/H0/VI,
 B_0/H3/H4/V3,B_1/H4/H5/V4,B_2/H2/H3/V3,
 B_3/H4/V3/V4,B_4/H5/H0/V4%
 } {
 \node[lab] at (barycentric cs:\a=1,\b=1,\c=1) {$\name$};
 }

 \node[lab] at (1.49,2.58) {$e_0$};
 \node[lab,right] at ({1.5*sqrt(3)+0.16},0) {$e_1$};
 \node[lab] at (1.49,-2.58) {$e_2$};
 \node[lab] at (-1.49,-2.58) {$e_0$};
 \node[lab,left] at ({-1.5*sqrt(3)-0.16},0) {$e_1$};
 \node[lab] at (-1.49,2.58) {$e_2$};

 \foreach \v in {H0,H1,H2,H3,H4,H5,V3,V4,VI} {
 \node[pt] at (\v) {};
 }
 \node[lab,above=3pt,inner sep=0pt] at (H0) {$0$};
 \node[lab,above right=3pt,inner sep=0pt] at (H1) {$1$};
 \node[lab,below right=3pt,inner sep=0pt] at (H2) {$2$};
 \node[lab,below=3pt,inner sep=0pt] at (H3) {$0$};
 \node[lab,below left=3pt,inner sep=0pt] at (H4) {$1$};
 \node[lab,above left=3pt,inner sep=0pt] at (H5) {$2$};
 \node[lab,left=5pt,yshift=-1pt,inner sep=0pt] at (V4) {$4$};
 \node[lab,right=5pt,yshift=-1pt,inner sep=0pt] at (VI) {$\infty$};
 \node[lab,below right=3pt,inner sep=0pt] at (V3) {$3$};
\end{tikzpicture}
\caption{The cellular embedding of $T_6$ in the projective plane.}
\label{fig:P6}
\end{figure}
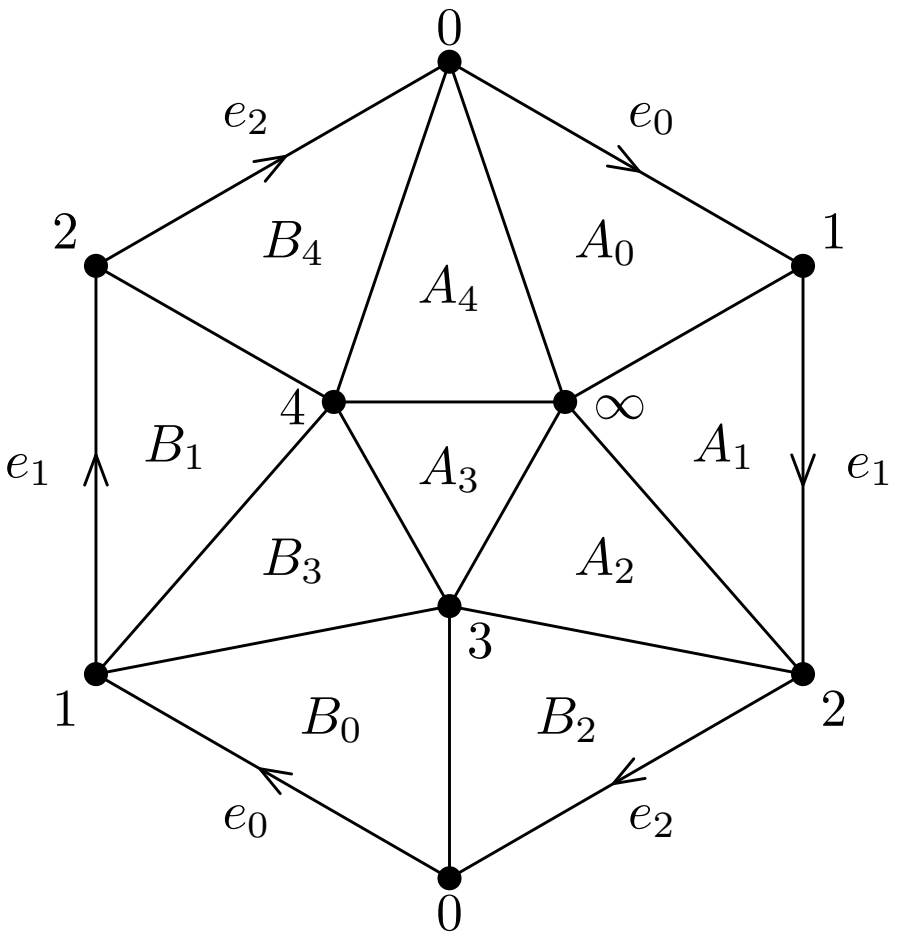

Let $T_6$ be the graph cellularly embedded in the projective plane with vertex set $\Z_5\cup\{\infty\}$ whose faces are the ten triangles
\[
A_i=\{\infty,i,i+1\}\quad\text{and}\quad B_i=\{i,i+1,i+3\}\qquad(i\in\Z_5).
\]
This is the triangular embedding of $K_6$ in the projective plane~\cite{MT01}.
Figures~\ref{fig:T7} and~\ref{fig:P6} illustrate $T_7$ and $T_6$, respectively.
In both figures, boundary edges with the same label are identified in the indicated directions, and repeated vertex labels represent the same vertex.

\begin{lemma}[{\cite[Corollary~4.2]{KR02}}]\label{lem:KR}
If $K_n$ with $n\ge5$ is embedded as a triangulation, then its face hypergraph is not $2$-colorable.
In particular, the face hypergraphs of $T_7$ and $T_6$ are not $2$-colorable.
\end{lemma}

\begin{proposition}\label{prop:lower}
Let $\Sigma$ be a surface other than the sphere.
\begin{enumerate}[label=(\roman*),nosep]
\item\label{it:gen3-TDC} 
There is a graph of minimum degree $3$ embeddable in $\Sigma$ with no $2$-TDC. 
In particular, $d(\Sigma)\ge4$.
\item\label{it:gen3-half} 
There is a bipartite graph embeddable in $\Sigma$ with bipartition $(S,T)$ and no half-$2$-TDC on $T$, where every vertex of $S$ has degree $3$.
\end{enumerate}
\end{proposition}

\begin{proof}
Let $R$ be the vertex--face incidence graph of $T_6$ if $\Sigma$ is nonorientable and that of $T_7$ if $\Sigma$ is orientable.
By Subsection~\ref{sec:embedded}, $R$ embeds in $\mathbb{N}_1$ or $\mathbb{S}_1$, respectively.
The surface $\Sigma$ is obtained from this surface by adding crosscaps or handles, and hence $R$ embeds in $\Sigma$.
Every vertex of $R$ corresponding to a face has degree $3$, and every vertex corresponding to a vertex of $T_6$ or $T_7$ has degree $5$ or $6$.
Thus $\delta(R)=3$.
By Lemmas~\ref{lem:incid} and~\ref{lem:KR}, $R$ has neither a half-$2$-TDC on the set of vertices of $T_6$ or $T_7$ nor a $2$-TDC.
This proves~\ref{it:gen3-TDC} and~\ref{it:gen3-half}.
\end{proof}

A \emph{Fano plane} is a hypergraph with seven vertices and seven hyperedges of size $3$ such that every two vertices lie in exactly one common hyperedge.
The Fano plane is not $2$-colorable (see~\cite{Sey74}).
The faces $\Delta_i$ of $T_7$ form a Fano plane on $\Z_7$.
Adding to $T_7$ a vertex inside each face $\Delta_i$, adjacent to the three vertices of that face, gives a triangulation of the torus with $14$ vertices and no $2$-TDC, since a $2$-TDC would restrict to a proper $2$-coloring of the Fano plane $\{\Delta_i:i\in\Z_7\}$.
This establishes the claim in~\cite{GH18}.
The example given there is $T(K_5)$, which has a $2$-TDC by Remark~\ref{rem:K5} below.

\begin{remark}\label{rem:K5}
Goddard and Henning~\cite{GH18} state that $T(K_5)$ has no $2$-TDC, where $T(K_5)$ is obtained from a cellular embedding of $K_5$ in a surface by adding in each face a new vertex adjacent to the vertices of that face.
However, $T(K_5)$ has a $2$-TDC.
Since $K_5$ is not planar, Lemma~\ref{lem:euler}\ref{it:euler-inequality} shows that the embedding has at most $6$ faces, and each face is incident to at least $3$ distinct vertices, since $K_5$ has no vertex of degree $1$.
Hence there is a set $X$ of three vertices of $K_5$ that is not the vertex set of a face.
Color $X$ with $1$, the other two vertices of $K_5$ with $2$, and the new vertices arbitrarily.
No face is monochromatic. 
Hence every new vertex has neighbors of both colors, and every vertex of $K_5$ has neighbors of both colors among the other vertices of $K_5$.
\end{remark}

\subsection{From half-\texorpdfstring{$2$}{2}-TDCs to \texorpdfstring{$2$}{2}-TDCs}\label{sec:transfer}

We now establish a sufficient condition for the existence of $2$-TDCs in classes of graphs closed under taking subgraphs.
The condition involves only bipartite graphs in the class.

\begin{theorem}\label{thm:transfer}
Let $\cG$ be a class of graphs that is closed under taking subgraphs, and let $k\ge4$ be an integer.
Suppose that every bipartite graph in $\cG$ with a bipartition $(S,T)$ such that every vertex of $S$ has degree at least $k$ has a half-$2$-TDC on $T$.
Then every graph $G\in\cG$ with $\delta(G)\ge k$ has a $2$-TDC.
\end{theorem}

\begin{proof}
Suppose that the theorem fails.
Since $\cG$ is closed under taking subgraphs and the components can be colored separately, there is a connected counterexample $G$.
Choose an inclusion-minimal set $A\subseteq V(G)$ for which the family $(N_G(a))_{a\in A}$ is not $2$-colorable.
Let $N_G(A)=\bigcup_{a\in A}N_G(a)$ and let $\cH$ be the resulting critical hypergraph on $N_G(A)$.

If $A=V(G)$, then $\cH$ has as many hyperedges as vertices and $\deg_{\cH}(v)=\deg_G(v)\ge k$ for every $v\in V(G)$.
Since every hyperedge of $\cH$ also has size at least $k\ge4$, this contradicts Theorem~\ref{thm:tho}.
Thus $A\subsetneq V(G)$.

We show that $A$ is independent.
Suppose otherwise, and let $Q$ be the vertex set of any component of $G[A]$ containing an edge.
Since $G$ is connected and $Q\subseteq A\subsetneq V(G)$, some edge $zy$ of $G$ has $z\in Q$ and $y\notin Q$.
No edge joins $Q$ to $A\setminus Q$, so $y\notin A$.
Consider the homogeneous system
\[
\sum_{v\in N_G(a)\cap Q}x_v=0\qquad(a\in Q\setminus\{z\}).
\]
Its solution space has dimension at least $|Q|-|Q\setminus\{z\}|=1$, and so there is a nonzero solution $x\in\mathbb{R}^Q$. Let $X=\{v\in Q:x_v\ne0\}$.
Some hyperedge of $\cH$ meets $X$, since every vertex of $Q$ has a neighbor in $Q$.
By criticality, we can color $N_G(A)\setminus X$ so that every hyperedge disjoint from $X$ sees both colors.

Assign one color to the positive coordinates and the other to the negative coordinates.
Every hyperedge meeting $X$ is indexed by a vertex of $Q$, since $Q$ is a component of $G[A]$.
By the equations above, every such hyperedge except possibly $N_G(z)$ contains coordinates of both signs.
If $N_G(z)$ meets $X$, choose the assignment of colors to signs so that some vertex of $N_G(z)\cap X$ receives the color opposite to that of $y$.
This properly colors $\cH$, a contradiction.

Thus $A$ is independent.
The edges between $A$ and $N_G(A)$ form a bipartite subgraph of $G$ in which every vertex of $A$ has degree at least $k$.
By hypothesis, this bipartite subgraph has a half-$2$-TDC on $N_G(A)$, giving a proper $2$-coloring of $\cH$, a contradiction.
\end{proof}

\begin{proof}[Proof of Theorem~\ref{thm:main}]
Let $\Sigma$ be a surface of Euler genus at most $3$.
The class of graphs embeddable in $\Sigma$ is closed under taking subgraphs.
Hence Theorems~\ref{thm:half} and~\ref{thm:transfer} give $d(\Sigma)\le4$.
Proposition~\ref{prop:lower}\ref{it:gen3-TDC} gives equality when $\Sigma$ is not the sphere.
\end{proof}

\section{Proof of Theorem~\ref{thm:asym}}\label{sec:asym}

Recall that for each integer $k\ge 2$, $m_2(k)$ is the minimum number of hyperedges of a $k$-uniform hypergraph that is not $2$-colorable.
Erd\H{o}s~\cite{Erd63,Erd64} proved that
\begin{equation}\label{eq:property-b-bounds}
2^{k-1}\le m_2(k)=O(k^2 2^k).
\end{equation}
The lower bound follows since, in a uniformly random $2$-coloring, each hyperedge is monochromatic with probability $2^{1-k}$.
If a hypergraph whose hyperedges all have at least $k$ vertices is not $2$-colorable, then replacing every hyperedge by a $k$-element subset of it gives a non-$2$-colorable $k$-uniform hypergraph with at most as many hyperedges.
Thus it has at least $m_2(k)$ hyperedges, and $m_2(k)\le m_2(k+1)$.

We use the following bounds to prove Theorem~\ref{thm:asym}.

\begin{proposition}\label{prop:genus}
Let $\Sigma$ be a surface of Euler genus $g$, and let $k\ge4$ be an integer.
\begin{enumerate}[label=(\roman*),nosep]
\item\label{it:genus-d} 
If $(k-4)\,m_2(k)\ge2g-5$, then $d(\Sigma)\le k$.
\item\label{it:genus-low} 
If $g\ge2(k-1)\,m_2(k)-1$, then $d(\Sigma)\ge k+1$.
\end{enumerate}
\end{proposition}

\begin{proof}
\ref{it:genus-d}
Suppose that a hypergraph of minimum hyperedge size at least $k$ embeddable in $\Sigma$ is not $2$-colorable, and choose a critical subhypergraph $\cH$ without isolated vertices.
Since $|E(\cH)|\ge m_2(k)$, Lemma~\ref{lem:count} gives
\[
(k-4)m_2(k)\le\sum_{e\in E(\cH)}(|e|-4)\le2g-6,
\]
contrary to the hypothesis.
Thus every such hypergraph is $2$-colorable, and Theorem~\ref{thm:transfer} applied to the class of graphs embeddable in $\Sigma$ gives $d(\Sigma)\le k$.

\ref{it:genus-low}
We adapt the construction of Zelinka~\cite{Zel89}.
Let $\cH$ be a non-$2$-colorable $k$-uniform hypergraph with $m=m_2(k)$ hyperedges, $n$ vertices, and no isolated vertices.
By minimality and Lemma~\ref{lem:seymour}, we have $k\le n\le m$.
Let $G$ be the incidence graph of the hypergraph obtained from $\cH$ by adding $k$ copies of $V(\cH)$ as hyperedges.
Then $G$ is connected, has minimum degree $k$, and has no $2$-TDC by Lemma~\ref{lem:incid}.
By Lemma~\ref{lem:euler}\ref{it:orientable-cellular} and Euler's formula, $G$ embeds in an orientable surface $\mathbb S_h$ with
\[
2h\le |E(G)|-|V(G)|+1=(k-1)(m+n-1)\le2(k-1)m-2.
\]
Hence $G$ embeds in $\Sigma$ by Subsection~\ref{sec:embedded}, giving $d(\Sigma)\ge k+1$.
\end{proof}

Radhakrishnan and Srinivasan~\cite{RS00} proved that
\[
m_2(k)=\Omega\!\left(2^k\sqrt{\frac{k}{\ln k}}\right).
\]
See also~\cite{CK15}.
These bounds and~\eqref{eq:property-b-bounds} give
$\tfrac12\le\theta_-\le\theta_+\le2$.

\begin{proof}[Proof of Theorem~\ref{thm:asym}] For each integer $k\ge 2$, let $\lambda(k)=\log_2 m_2(k)-k$.
Let $\rho(\Sigma)=(\log_2 g-d(\Sigma))/\log_2\log_2 g$.
By~\eqref{eq:property-b-bounds}, $-1\le\lambda(k)\le2\log_2k+O(1)$.
Let $D=d(\Sigma)$.
For each fixed integer $k\ge 4$, Proposition~\ref{prop:genus}\ref{it:genus-low} gives $D\ge k+1$ for all sufficiently large $g$.
Hence $D\to\infty$ as $g\to\infty$.
Let $g$ be large enough that $D\ge6$.
As $d(\Sigma)>D-1$, Proposition~\ref{prop:genus}\ref{it:genus-d} with $k=D-1$ gives $(D-5)\,m_2(D-1)\le2g-6$, and as $d(\Sigma)<D+1$, Proposition~\ref{prop:genus}\ref{it:genus-low} with $k=D$ gives $g<2D\,m_2(D)$.
Hence
\[
\log_2(D-5)+\lambda(D-1)-2\ <\ \log_2 g-D\ <\ \log_2 D+\lambda(D)+1 .
\]
With the bounds on $\lambda$, this gives $\log_2 g-3\log_2\log_2 g-O(1)\le D<\log_2 g+3$.
Hence $\log_2 D=\log_2\log_2 g+o(1)$, and dividing by $\log_2\log_2 g$ yields
\[
1+\frac{\lambda(D-1)}{\log_2(D-1)}-o(1)\ \le\ \rho(\Sigma)\ \le\ 1+\frac{\lambda(D)}{\log_2 D}+o(1).
\]
Thus $\liminf\rho\ge1+\theta_-$ and $\limsup\rho\le1+\theta_+$.

Conversely, let $k\ge5$.
Every surface $\Sigma$ of Euler genus $g_k=\lceil(k-4)\,m_2(k)/2\rceil$ satisfies $d(\Sigma)\le k$ by Proposition~\ref{prop:genus}\ref{it:genus-d}. 
Hence $\log_2 g_k-d(\Sigma)\ge\log_2(k-4)+\lambda(k)-1$. 
As $\log_2\log_2 g_k=\log_2k+o(1)$, this gives $\rho(\Sigma)\ge1+\lambda(k)/\log_2k-o(1)$.
Every surface $\Sigma$ of Euler genus $g'_k=2(k-1)\,m_2(k)-1$ satisfies $d(\Sigma)\ge k+1$ by Proposition~\ref{prop:genus}\ref{it:genus-low}. 
Hence $\log_2 g'_k-d(\Sigma)\le\log_2k+\lambda(k)$, and $\rho(\Sigma)\le1+\lambda(k)/\log_2k+o(1)$.
Letting $k\to\infty$ along sequences with $\lambda(k)/\log_2k\to\theta_+$ and $\to\theta_-$, respectively, gives $\limsup\rho\ge1+\theta_+$ and $\liminf\rho\le1+\theta_-$.
The remaining assertions follow from $\frac12\le\theta_-\le\theta_+\le2$.
\end{proof}

\section{Further remarks}\label{sec:concl}

\subsection{Total domatic numbers}\label{subsec:total-domatic}

We consider a non-$2$-colorable $4$-uniform hypergraph from a construction of Seymour~\cite{Sey74a} and Toft~\cite{Tof75}, and we determine the Euler genus of its incidence graph.

Let $X=\{x_1,x_2,x_3\}$, $U=\{u_1,u_2,u_3,u_4\}$, and $V=\{v_1,v_2,v_3,v_4\}$ be pairwise disjoint sets.
Let $H_T$ be the $4$-uniform hypergraph on $X\cup U\cup V$ with the following $23$ hyperedges.
For $1\le i\le4$, let $e_{13+i}=\{u_i\}\cup(V\setminus\{v_i\})$ and 
\[
\begin{aligned}
e_{3i-2}&=\{u_i,v_i,x_1,x_2\}, & e_{3i-1}&=\{u_i,v_i,x_2,x_3\}, &
e_{3i}&=\{u_i,v_i,x_1,x_3\}.
\end{aligned}
\]
Let $e_{13}=U$, and let $e_{18},\ldots,e_{23}$ be the hyperedges $\{v_a,v_b\}\cup(U\setminus\{u_a,u_b\})$ for $1\le a<b\le4$, indexed in lexicographic order of $(a,b)$.
This is Toft's construction~\cite{Tof75} applied to the triangle on $X$.
Hence $H_T$ is not $2$-colorable~\cite{MPS15}.
 Every vertex of $H_T$ has degree at least $4$.
Let $G_T$ be the incidence graph of $H_T$.
The hyperedges containing two vertices of $X$ show that $G_T$ is connected.
The graph $G_T$ has $34$ vertices, $92$ edges, and minimum degree $4$.
By Lemma~\ref{lem:incid}, it has no $2$-TDC.

\begin{table}[!t]
\centering
\small
\begin{tabular}{@{}cl@{\qquad}cl@{\qquad}cl@{}}
\toprule
Face & Facial walk & Face & Facial walk & Face & Facial walk \\
\midrule
$f_1$ & $e_1\,u_1\,e_2\,v_1$ & $f_{15}$ & $e_{10}\,x_2\,e_{11}\,u_4$ & $f_{29}$ & $e_{18}\,u_4\,e_{21}\,v_2$ \\
$f_2$ & $e_1\,v_1\,e_3\,x_1$ & $f_{16}$ & $e_{11}\,v_4\,e_{12}\,u_4$ & $f_{30}$ & $e_{18}\,v_1\,e_{20}\,u_3$ \\
$f_3$ & $e_1\,x_1\,e_4\,x_2$ & $f_{17}$ & $e_{13}\,u_1\,e_{23}\,u_2$ & $f_{31}$ & $e_{19}\,u_2\,e_{20}\,v_1$ \\
$f_4$ & $e_2\,u_1\,e_3\,x_3$ & $f_{18}$ & $e_{13}\,u_4\,e_{18}\,u_3$ & $f_{32}$ & $e_{20}\,u_2\,e_{23}\,v_4$ \\
$f_5$ & $e_2\,x_3\,e_{11}\,x_2$ & $f_{19}$ & $e_{14}\,u_1\,e_{22}\,v_4$ & $f_{33}$ & $e_{20}\,v_4\,e_{22}\,u_3$ \\
$f_6$ & $e_4\,v_2\,e_5\,u_2$ & $f_{20}$ & $e_{14}\,v_2\,e_{21}\,u_1$ & $f_{34}$ & $e_{21}\,v_3\,e_{23}\,u_1$ \\
$f_7$ & $e_4\,x_1\,e_6\,v_2$ & $f_{21}$ & $e_{14}\,v_3\,e_{17}\,v_2$ & $f_{35}$ & $e_1\,x_2\,e_5\,v_2\,e_{22}\,u_1$ \\
$f_8$ & $e_5\,x_2\,e_8\,x_3$ & $f_{22}$ & $e_{14}\,v_4\,e_{15}\,v_3$ & $f_{36}$ & $e_2\,x_2\,e_4\,u_2\,e_{15}\,v_1$ \\
$f_9$ & $e_5\,x_3\,e_6\,u_2$ & $f_{23}$ & $e_{15}\,u_2\,e_{19}\,v_3$ & $f_{37}$ & $e_3\,u_1\,e_{13}\,u_3\,e_7\,x_1$ \\
$f_{10}$ & $e_7\,u_3\,e_8\,x_2$ & $f_{24}$ & $e_{15}\,v_4\,e_{16}\,v_1$ & $f_{38}$ & $e_3\,v_1\,e_{18}\,v_2\,e_6\,x_3$ \\
$f_{11}$ & $e_7\,v_3\,e_9\,x_1$ & $f_{25}$ & $e_{16}\,u_3\,e_{22}\,v_2$ & $f_{39}$ & $e_6\,x_1\,e_{10}\,u_4\,e_{13}\,u_2$ \\
$f_{12}$ & $e_8\,u_3\,e_9\,v_3$ & $f_{26}$ & $e_{16}\,v_2\,e_{17}\,v_1$ & $f_{40}$ & $e_7\,x_2\,e_{10}\,v_4\,e_{23}\,v_3$ \\
$f_{13}$ & $e_9\,x_3\,e_{12}\,x_1$ & $f_{27}$ & $e_{17}\,u_4\,e_{19}\,v_1$ & $f_{41}$ & $e_8\,v_3\,e_{19}\,u_4\,e_{12}\,x_3$ \\
$f_{14}$ & $e_{10}\,x_1\,e_{12}\,v_4$ & $f_{28}$ & $e_{17}\,v_3\,e_{21}\,u_4$ & $f_{42}$ & $e_9\,u_3\,e_{16}\,v_4\,e_{11}\,x_3$ \\
\bottomrule
\end{tabular}
\caption{The facial walks of the embedding of $G_T$ in $\mathbb{S}_9$. 
Faces $f_1,\ldots,f_{34}$ are bounded by $4$-cycles, and faces $f_{35},\ldots,f_{42}$ are bounded by $6$-cycles. 
Each walk is written as a cyclic sequence of vertices.}
\label{tab:faces}
\end{table}

\begin{figure}[!t]
\centering
\begin{tikzpicture}[x=1cm,y=1cm,line cap=round,line join=round,
 pathline/.style={line width=.8pt},
 direction/.style={postaction={decorate},decoration={markings,
 mark=at position .55 with {\arrow{Stealth[length=2mm]}}}}]
 \foreach \shift/\surface in {0/{\mathbb S_9},6/{\mathbb N_{18}}}{
 \node at (\shift+1.55,1.43) {$\surface$};
 }
 \foreach \dx/\dy/\face/\up/\down/\forward in {
 0/0/5/2/11/1,0/-2.35/8/8/5/1,
 6/0/5/2/8/1,6/-2.35/8/11/5/0}{
 \begin{scope}[shift={(\dx,\dy)}]
 \coordinate (L) at (0,0);
 \coordinate (U) at (1.55,.72);
 \coordinate (R) at (3.1,0);
 \coordinate (B) at (1.55,-.72);
 \ifnum\face=5
 \tikzset{upper/.style={solid},lower/.style={dashed}}
 \else
 \tikzset{upper/.style={dashed},lower/.style={solid}}
 \fi
 \draw[pathline,upper] (U)--(R);
 \draw[pathline,lower] (R)--(B)--(L);
 \ifnum\forward=1 \draw[pathline,upper,direction] (L)--(U);
 \else \draw[pathline,upper,direction] (U)--(L);\fi
 \foreach \v in {L,U,R,B} \fill (\v) circle (1.5pt);
 \node[left] at (L) {$x_2$};
 \node[right] at (R) {$x_3$};
 \node[above] at (U) {$e_{\up}$};
 \node[below] at (B) {$e_{\down}$};
 \node at (1.55,0) {$f_{\face}$};
 \end{scope}
 }
 \node at (4.55,-1.15) {$\longrightarrow$};
\end{tikzpicture}
\caption{A different pairing of the four paths between $x_2$ and $x_3$ gives the new facial walks $f_5$ and $f_8$.
The dashed paths exchange faces.
Repeated labels denote the same vertex, and the arrows specify the traversals used in the proof.}
\label{fig:face-switch}
\end{figure}
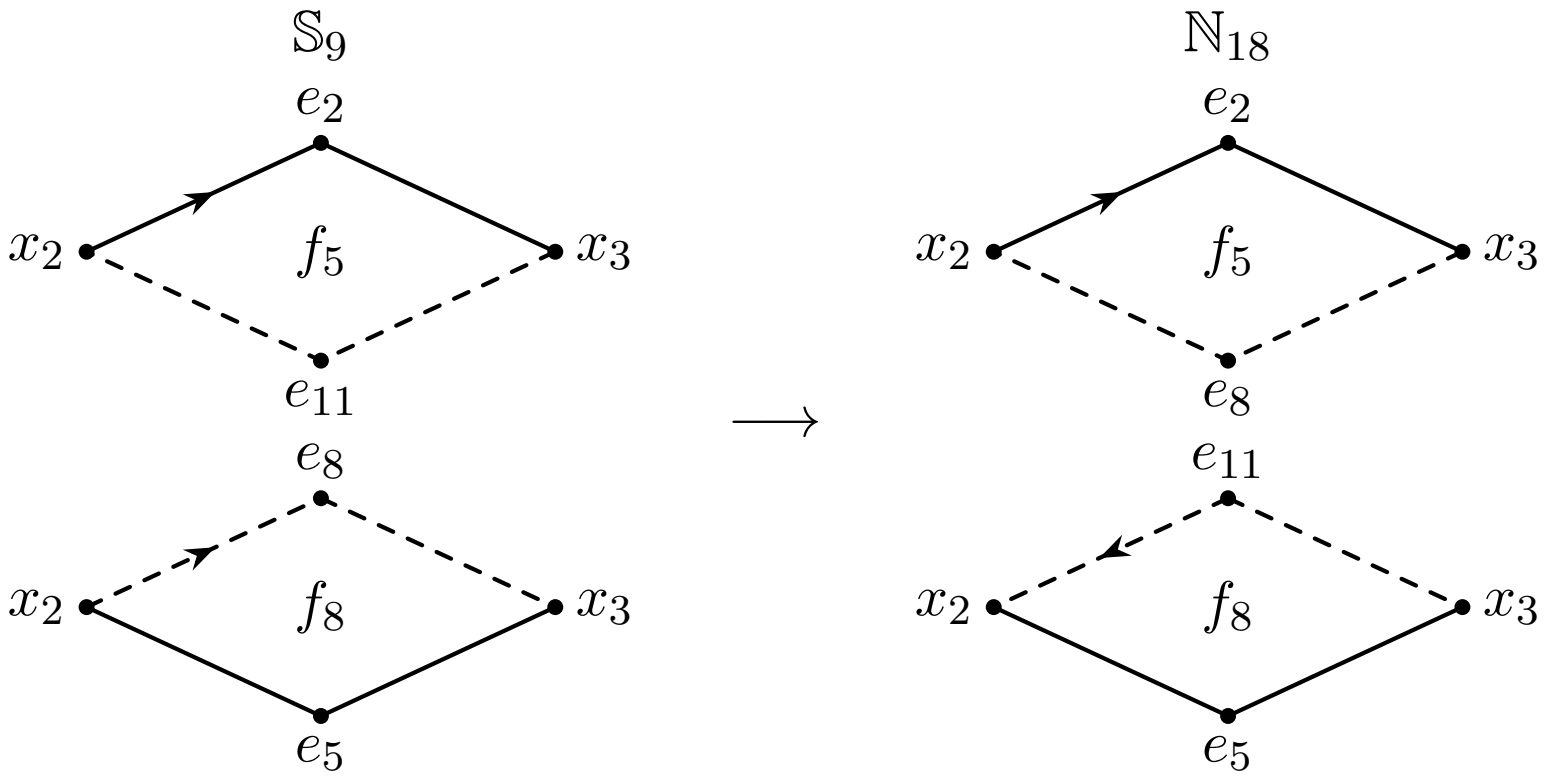

\begin{proposition}\label{prop:embed_new}
The graph $G_T$ has cellular embeddings in both $\mathbb{S}_9$ and $\mathbb{N}_{18}$, each with $34$ faces bounded by $4$-cycles and $8$ faces bounded by $6$-cycles.
Moreover, $G_T$ cannot be embedded in a surface of Euler genus less than $18$.
\end{proposition}

\newpage
\begin{proof}
Table~\ref{tab:faces} lists $34$ cycles of length $4$ and $8$ of length $6$ in $G_T$, and each edge of $G_T$ occurs twice, in opposite directions.
For each vertex $v$, form its link on $N_{G_T}(v)$ by adding an edge $ab$ for each passage $a,v,b$ in the listed cycles.
The link at every vertex is a single cycle.
Thus gluing one polygon for each listed cycle along equally labeled sides gives disk neighborhoods at all vertices and edges, and hence a cellular embedding of $G_T$ in a closed connected surface.
The listed directions induce opposite directions along every shared edge, so the surface is orientable. 
Its Euler characteristic is $34-92+42=-16$, and hence it is homeomorphic to $\mathbb S_9$.

For the second embedding, replace just $f_5$ and $f_8$ by the following cyclic walks, as shown in Figure~\ref{fig:face-switch}.
\[
 f_5=x_2\,e_2\,x_3\,e_8,
 \qquad
 f_8=x_3\,e_{11}\,x_2\,e_5.
\]
The same four paths occur, so each edge still occurs twice and only the links at $x_2$ and $x_3$ change.
The new links there are the cycles
\[
\begin{aligned}
x_2&\colon e_{10},e_{11},e_5,e_1,e_4,e_2,e_8,e_7, \qquad \quad x_3\colon e_3,e_2,e_8,e_{12},e_9,e_{11},e_5,e_6.
\end{aligned}
\]
Hence these walks also give a cellular embedding of Euler characteristic $-16$.
Along the cyclic sequence $f_5,f_4,f_{37},f_{10},f_5$, successive faces share the edges $x_3e_2$, $u_1e_3$, $u_3e_7$, and $x_2e_8$, respectively.
The listed traversals are opposite on the first three edges and agree on the last.
Reversing face orientations cannot make all four pairs of traversals opposite, since the first three pairs require the same choice of reversal and the last requires opposite choices.
Thus the surface is nonorientable and homeomorphic to $\mathbb N_{18}$.

For the last assertion, fix a cellular embedding of $G_T$ in a surface of minimum Euler genus $\gamma$ by Lemma~\ref{lem:euler}\ref{it:min-genus-cellular}.
Let $E_1=\{e_1,\ldots,e_{12}\}$ and $E_2=\{e_{13},\ldots,e_{23}\}$.
Every hyperedge in $E_1$ meets $X$ in two vertices and contains both $u_i$ and $v_i$ for some $i$, whereas no hyperedge in $E_2$ meets $X$ or contains both $u_i$ and $v_i$ for any $i$.
Hence every hyperedge in $E_1$ meets each hyperedge in $E_2$ in at most one vertex.
Call a corner at a vertex of $H_T$ \emph{mixed} if it is formed by a hyperedge in each of $E_1$ and $E_2$.
Each of the eight vertices in $U\cup V$ lies in hyperedges of both classes, so the class changes at least twice in the cyclic order of its incident hyperedges.
Thus there are at least $16$ mixed corners.
Let $f$ be a face of length $2r$, where $r\ge2$.
The mixed corners on $f$ correspond to changes of class in the cyclic sequence of its $r$ hyperedge occurrences, so their number is even and at most $r$.
If $r=2$, there are no mixed corners by Lemma~\ref{lem:local}\ref{it:corner4}.
If $r=3$, there are at most two, and if $r\ge4$, there are at most $r\le2r-4$.
Thus each face of length $2r$ has at most $2r-4$ mixed corners.
Let $F$ be the face set and let $|f|$ denote the length of a face $f$.
Counting mixed corners gives
\[
16\le\sum_{f\in F}(|f|-4)=184-4|F|.
\]
Hence $|F|\le42$, and Euler's formula gives $\gamma=2-34+92-|F|\ge18$.
\end{proof}

We use the bound $m_2(5)\ge 32$ of Grill and Linzmayer~\cite{GL24} to prove the following corollary.

\begin{corollary}\label{thm:genus18}
Let $\Sigma$ be a surface of Euler genus at most $18$.
Then $d(\Sigma)\le5$.
Moreover, $d(\mathbb S_9)=d(\mathbb N_{18})=5$.
\end{corollary}

\begin{proof}
We have $2g(\Sigma)-5\le31<m_2(5)$ for $g(\Sigma)\le18$.
Hence Proposition~\ref{prop:genus}\ref{it:genus-d} gives $d(\Sigma)\le5$.
Since $G_T$ has minimum degree $4$ and no $2$-TDC, Proposition~\ref{prop:embed_new} gives $d(\mathbb S_9)\ge5$ and $d(\mathbb N_{18})\ge5$.
Hence $d(\mathbb S_9)=d(\mathbb N_{18})=5$.
\end{proof}

The range of Euler genera in the first assertion of Corollary~\ref{thm:genus18} can be extended by refining the counting argument, for example by using the random greedy coloring method for hypergraphs (see~\cite{GL24}).
We do not pursue such numerical refinements here.

The exact values established above are
$d(\mathbb S_0)=3$,
$d(\mathbb N_1)=d(\mathbb S_1)=d(\mathbb N_2)=d(\mathbb N_3)=4$,
and $d(\mathbb S_9)=d(\mathbb N_{18})=5$. 
For surfaces $\Sigma$ of Euler genus between $4$ and $17$,
we have $d(\Sigma)\in\{4,5\}$.
It remains to determine $d(\Sigma)$ for these surfaces.

\subsection{Weak colorings}\label{subsec:weak}

Let $G$ be a cellularly embedded graph, possibly with multiple edges, such that every face is incident to at least two distinct vertices.
A \textit{weak coloring} of $G$ is a vertex coloring in which each face is incident to vertices of at least two colors.
We write $\chi_w(G)$ for the minimum number of colors in a weak coloring of $G$. 
The size of a face is the number of distinct vertices incident to it.
The weak colorings of $G$ are exactly the proper colorings of its face hypergraph, defined in Subsection~\ref{sec:hypergraphs}.
For related work on weak colorings and face hypergraphs,
see~\cite{KR02,DKS05,EN21}.

Every plane graph with minimum face size at least $3$ has a weak $2$-coloring (see~\cite{KR02}).
Applying Theorem~\ref{thm:half} to the vertex--face incidence graph of $G$ gives a weak $2$-coloring of $G$ if the surface has Euler genus at most $3$ and $G$ has minimum face size at least $4$.
For integers $t\ge2$ and $k\ge2$, let $m_t(k)$ be the minimum number of hyperedges of a $k$-uniform hypergraph that is not $t$-colorable.
The following proposition gives bounds on the minimum face size needed to guarantee a weak $t$-coloring on surfaces of Euler genus $g$ in terms of $m_t(k)$. 

\begin{proposition}\label{prop:weak-alon}
Let $k\ge5$ and $t\ge2$ be integers, and let $G$ be a graph, possibly with multiple edges, cellularly embedded in a surface of Euler genus $g$ with minimum face size at least $k$.
If $(k-4)m_t(k)>2g-4$, then $\chi_w(G)\le t$.
\end{proposition}

\begin{proof}
Suppose that $\chi_w(G)>t$, and take an edge-minimal non-$t$-colorable subhypergraph $\cH$ of the face hypergraph of $G$, without isolated vertices, with $n$ vertices and $m$ hyperedges.
The proof of Lemma~\ref{lem:seymour} also applies to $t$ colors, giving $n\le m$.
The incidence graph $I$ of $\cH$ is connected by edge-minimality and has minimum degree at least $2$, since a vertex in only one hyperedge could be colored last.
Since $\cH$ is embeddable in the same surface, $I$ has a cellular embedding in a surface of Euler genus at most $g$.
Every facial walk in this embedding has length at least $4$.
Hence Euler's formula gives
\[
km\le |E(I)|\le2(n+m)+2g-4\le4m+2g-4.
\]
Replacing each hyperedge of $\cH$ by a $k$-element subset preserves non-$t$-colorability, so $m\ge m_t(k)$.
Hence $(k-4)m_t(k)\le2g-4$, a contradiction.
\end{proof}

Alon~\cite{Alo85} proved that $m_t(k)>A_k(t)$, where
\[
A_k(t)=(k-1)\left\lceil\frac tk\right\rceil\left\lfloor\frac{(k-1)t}{k}\right\rfloor^{k-1}.
\]
The first-moment bound also gives $m_t(k)>t^{k-1}$, since the events that individual hyperedges are monochromatic overlap.
Thus Proposition~\ref{prop:weak-alon} gives $\chi_w(G)\le t$ when
$
g\le2+\frac{k-4}{2}\max\{t^{k-1},A_k(t)\}$.
For $g\ge5$ and minimum face size $k\ge3$, Dvo\v{r}\'ak, Kr\'al', and \v{S}krekovski~\cite{DKS05} proved
\[
\chi_w(G)\le3\left\lceil\left(\frac{g-2}{2}\right)^{1/k}\right\rceil.
\]
Let $t\ge6$ and $a=\lfloor t/3\rfloor$.
Then this gives $\chi_w(G)\le t$ when $g\le2+2a^k$.
For $k\ge5$, we have $(k-1)\lceil t/k\rceil\ge\lfloor(k-1)t/k\rfloor\ge2a$, and hence $A_k(t)\ge(2a)^k$.
Since $(k-4)2^{k-1}>2$, our bound gives a larger genus range for every $k\ge5$ and $t\ge6$.
This comparison concerns ordinary colorings, whereas~\cite{DKS05} also gives list-coloring bounds.

\section*{Acknowledgments}

Boram Park was supported by the National Research Foundation of Korea (NRF) grant funded by the Korea government (MSIT) (No.~RS-2025-00523206) and by the New Faculty Startup Fund from Seoul National University.
Yoshio Sano was supported by JSPS KAKENHI Grant Number JP23K03194 and MEXT Supporting Pioneering Research through AI for 1,000 Discovery challenges Program (SPReAD) Japan Grant Number JPMXP1726292712.

\section*{Declaration of generative AI use}

Anthropic Claude was used to assist in preparing an initial draft. 
The authors subsequently revised the manuscript and take full responsibility for its final content.

\end{document}